\documentclass[11pt,reqno,a4paper]{amsart}

\usepackage[T1]{fontenc}
\usepackage{lmodern}
\usepackage{mathrsfs}
\usepackage{microtype} 

\usepackage[a4paper, margin=2.5cm]{geometry}

\usepackage{amssymb}
\usepackage{amsfonts}
\usepackage{mathtools}
\usepackage{mathrsfs}
\usepackage{dsfont}
\usepackage{amscd}
\usepackage[normalem]{ulem}

\usepackage{graphicx}
\usepackage{float}
\usepackage{tikz}
\usepackage{tikz-cd}
\usetikzlibrary{calc,babel,decorations.pathmorphing}

\usepackage{booktabs}
\usepackage{enumitem} 

\usepackage{xcolor}
\usepackage[
colorlinks=true,
linkcolor=blue,
citecolor=teal,
urlcolor=blue,
bookmarksdepth=2
]{hyperref}
\usepackage[capitalize,nameinlink,noabbrev]{cleveref}

\theoremstyle{plain}
\newtheorem{theorem}{Theorem}[section]
\newtheorem{lemma}[theorem]{Lemma}
\newtheorem{proposition}[theorem]{Proposition}

\newtheorem*{mainthm}{Main Theorem}
\newtheorem*{theorem*}{Theorem}

\theoremstyle{definition}

\theoremstyle{remark}
\newtheorem{remark}[theorem]{Remark}

\newcommand{\T}{\mathbb{T}}

\begin{document}

\title[MME's for endomorphisms with critical points]{Measures of Maximal Entropy for a Class of\\ $C^1$ Endomorphisms Displaying Critical Points}

\author{Yuri Lima}
\address{Instituto de Matemática e Estatística, Universidade de São Paulo, Rua do Matão, 1010, Cidade Universitária, 05508-090. São Paulo -- SP, Brazil}
\email{yurilima@gmail.com} 

\author{Cristina Lizana}
\address{Departamento de Matem\'{a}tica, Instituto de Matem\'{a}tica
		e Estat\'{i}stica, Universidade Federal da Bahia, 40170-110. Salvador -- BA, Brazil}
\email{clizana@ufba.br} 

\author{Elivan Neri}
\address{Centro Multidisciplinar de Bom Jesus da Lapa, Universidade Federal do Oeste da Bahia, 47600-000. Bom Jesus da Lapa -- BA, Brazil}
\email{elivan.lima@ufob.edu.br}

\dedicatory{Dedicated to the memory of Jacob Palis}

\date{}


\begin{abstract}
We study the class of robustly transitive endomorphisms with critical points on the torus introduced
by Lizana and Ranter \cite{lizanaranter}. Each such map $f$ is obtained as a $C^0$ perturbation of
an expanding linear map $L(x,y)=(\lambda_1 x,\lambda_2 y)$ with $1<\lambda_1<\lambda_2$; it
is partially hyperbolic with a one-dimensional center bundle and contains a blender.
Here, we give a geometric description of the critical set of $f$ and prove that it is
topologically exact.
We then use this information to prove that $f$ admits at
most one measure of maximal entropy; when it exists, this measure is expanding, adapted, and Bernoulli.
\end{abstract}

\maketitle

\section{Introduction}\label{sec:introduction}

One of the central problems in ergodic theory and dynamical systems is to
understand the statistical complexity of chaotic dynamics. A fundamental object
in this direction is a \emph{measure of maximal entropy} (MME), which is an
invariant probability measure that maximizes the Kolmogorov-Sina{\u\i} entropy among
all invariant probability measures.
The existence, uniqueness, and stability of MMEs are classical questions in the field and, in
many settings, remain open.

For uniformly hyperbolic diffeomorphisms, the theory is well developed: Adler and Weiss
characterized the unique MME for hyperbolic toral
automorphisms \cite{adler1970}, and Bowen extended this to Axiom~A
diffeomorphisms \cite{bowen1975,bowen1}; all these results used Markov partitions.
In the non-uniformly hyperbolic setting, much less is known.

In this article, we consider {\em endomorphisms with critical points} on compact surfaces, i.e. differentiable maps $f$
whose derivatives may fail to be isomorphisms; the {\em critical set} is
the set of points where $Df_x$ is not an isomorphism. The
analysis of the dynamics becomes considerably more delicate, as
contraction/expansion rates may collapse near the critical set, making it more difficult
to understand whether the critical set can create entropy.

We focus on the class of robustly transitive endomorphisms with
critical points introduced by Lizana and Ranter \cite{lizanaranter}. These maps
are obtained as \(C^0\) perturbations of a linear expanding map
\(L(x,y)=(\lambda_1 x,\lambda_2 y)\) with \(1<\lambda_1<\lambda_2\), preserving a
codimension-one partially hyperbolic structure with a one-dimensional center
bundle.
They are non-uniformly expanding: invariant measures with large entropy
have two positive Lyapunov exponents. Our main result is the following.

\begin{mainthm}\label{maintheorem}
There exists a robustly transitive endomorphism \(F:\mathbb{T}^2\to\mathbb{T}^2\)
homotopic to an expanding linear map, and a \(C^2\) neighbourhood
\(\mathcal{U}\) of \(F\), such that every \(G\in\mathcal{U}\) admits at most
one measure of maximal entropy. When it exists, this measure is expanding,
adapted, and Bernoulli. In particular, if \(G\in\mathcal{U}\) is
\(C^\infty\), then \(G\) possesses a unique measure of maximal entropy, which
is expanding, adapted, and Bernoulli.
\end{mainthm}

Above, a measure is Bernoulli if its lift to the natural extension is Bernoulli, see Section \ref{sec-natural-extension}.
Our approach, as in the uniformly hyperbolic case, also
uses Markov partitions. Araujo, Lima, and Poletti constructed
Markov partitions for non-invertible, non-uniformly hyperbolic systems on
manifolds \cite{araujo2024symbolic}. In the same context, Lima, Obata, and Poletti
proved the uniqueness of MMEs within each
homoclinic class \cite{yuriobatapoletti}. Both works require a set of conditions
on the phase space, the dynamics near the critical set, and the invariant measures.
Regarding the measures, they are required to be adapted; roughly speaking,
these are measures that are not too concentrated on the critical set. In the class we treat,
measures with large entropy are adapted; see Proposition \ref{prop:adaptedness}.


The proof of the Main Theorem consists of verifying the hypotheses
of \cite{yuriobatapoletti} guaranteeing the uniqueness of adapted MMEs.
This requires a careful analysis of the structure and dynamics near the critical set,
divided into the following steps:
\begin{enumerate}[label=$\circ$,leftmargin=*]
\item We first establish a refinement of the results of Lizana and Ranter \cite{lizanaranter},
showing that every map $G$ in a \(C^2\) neighborhood of $F$
is \emph{topologically exact}: for every nonempty open set \(U\subset\mathbb T^2\), there
exists \(n\in\mathbb{N}\) such that \(G^n(U)=\mathbb{T}^2\).
\item We prove that the critical set of $G$ is a simple closed regular curve and obtain
asymptotic bounds on the rate at which the determinant vanishes; these properties are sufficient
to verify the necessary assumptions on the dynamics of $G$ near the critical set.
\item As a consequence, we prove that any measure with large entropy
assigns zero measure to the forward iterates of the critical set, and that
every MME is adapted and expanding.
\end{enumerate}
With the above properties in hand, the results of \cite{yuriobatapoletti} apply
and imply the Main Theorem.

The paper is organized as follows. Section~\ref{sec:preliminaries} introduces
some preliminaries. Section~\ref{sec:example} recalls the construction of
Lizana and Ranter \cite{lizanaranter} and establishes a refinement of their theorem; it
also provides a geometric description of the critical set.
Section~\ref{section4} contains the main analytical estimates required to apply \cite{yuriobatapoletti}
and the proof of the Main Theorem.

\subsection*{Related results}
There is a large literature on the uniqueness of MMEs for various classes of non-uniformly
hyperbolic and partially hyperbolic diffeomorphisms. We mention some of them:
\begin{enumerate}[label=$\circ$,leftmargin=*]
\item Buzzi, Fisher, Sambarino, and V\'asquez proved that
Derived from Anosov (DA) systems have a unique MME \cite{buzzi2012maximal}.
\item Rodriguez Hertz, Rodriguez Hertz, Tahzibi, and Ures obtained a dichotomy of maximizing measures
for partially hyperbolic systems with compact center leaves \cite{HHTU12}.
\item Inspired by the work of Bowen \cite{bowen1975unique}, Climenhaga and Thompson
obtained sufficient conditions for the uniqueness of equilibrium states \cite{CT13}, 
which were successfully applied in a variety of contexts of diffeomorphisms \cite{CFT18,CFT19,CPZ20}.
\item Buzzi, Crovisier, and Sarig proved that $C^\infty$ transitive surface diffeomorphisms
have a unique MME \cite{BCS-Measure}.
\end{enumerate}
For endomorphisms, with and without critical points, we mention the following results:
\begin{enumerate}[label=$\circ$,leftmargin=*]
\item \'Alvarez and Cantarino obtained uniqueness of the MME for some codimension-one
partially hyperbolic endomorphisms on the torus \cite{AlvarezCantarino2023}.
\item Lima, Obata, and Poletti proved that $C^3$ perturbations of Viana maps
have at most one MME \cite{yuriobatapoletti}.
\item Rational maps \cite{Mane1983} and endomorphisms of the complex projective plane
\cite{BDuval2001} have a unique MME. There is also a recent preprint on the uniqueness
of MME for meromorphic maps on compact K\"ahler manifolds \cite{LZ26}. 
\end{enumerate}

\begin{remark}A distinctive feature of the class we treat, in contrast with Viana maps,
whose critical set is a graph over one of the variables, is that the critical
set is no longer a graph but rather a \emph{simple closed regular curve}. This is
one of the ingredients we develop here.
\end{remark}

	\section{Preliminaries}\label{sec:preliminaries}

	Let \(M\) be a compact Riemannian manifold and \(f:M\to M\) a \(C^r\)
	map. We call $f$ an {\em endomorphism}. 
	
	\medskip
	\noindent
	{\sc Critical set:} We call \(x\in M\) a \emph{critical point} of \(f\) if
	\(\det Df_x=0\); the {\em critical set} of $f$ is
	\[
	\mathscr{C}=\mathscr{C}_f:=\{x\in M:\det Df_x=0\}.
	\]

	\medskip
	\noindent
	{\sc Topological exactness:}
	We call \(f\) \emph{topologically exact} (or \emph{locally eventually
			onto}) if for every \(U\subset M\) nonempty open set, there is
		\(n\in\mathbb{N}\) such that \(f^{n}(U)=M\).

	\medskip
	\noindent
	{\sc Strong transitivity:} We call $f$ \emph{strongly transitive}
		if for every \(x\in M\setminus\mathscr{C}\), the backward orbit
		\(\bigcup_{k\ge 0}f^{-k}(x)\) is dense in \(M\).
	
	\medskip
	
	Clearly, strong transitivity implies topological transitivity.
	
	\begin{lemma}\label{lem:strong-transitive-open}
		The endomorphism \(f\) is strongly transitive if, and only if,
		\(\bigcup_{n\ge 0}f^{n}(U)=M\), for all nonempty open set  \(U\subset M\).
		In particular, if $f$ is topologically exact, then it is strongly transitive.
	\end{lemma}
	
	\begin{proof}
		Let \(f\) be strongly transitive and let \(U\subset M\) be nonempty open set.
		For any \(y\in M\), the backward orbit \(\bigcup_{k\ge 0}f^{-k}(y)\) is dense, so there
		exist \(z\in U\) and \(n\ge 0\) with \(f^{n}(z)=y\). Hence, \(y\in f^{n}(U)\).
		Now assume \(\bigcup_{n\ge 0}f^{n}(U)=M\) for every nonempty open \(U\).
		Given \(x\in M\), 
		there exists \(n\ge 0\) with \(x\in f^{n}(U)\). Since $U$ is arbitrary, the converse follows.
	\end{proof}

	\subsection{Natural extension, dominated splitting and partial hyperbolicity}\label{sec-natural-extension}
	
	Non-invertible dynamics can be studied using its natural extension.
	Let \((M,d)\) be a compact metric space and \(f:M\to M\) continuous.
	
	\medskip
	\noindent
	{\sc Natural extension:}
		 The \emph{natural extension} of \((M,d,f)\) is
		\[
		M_f=\Bigl\{\widetilde{x}=(x_k)_{k\in\mathbb{Z}}\in M^{\mathbb{Z}}:
		x_{k+1}=f(x_k),\ \forall k\in\mathbb{Z}\Bigr\}.
		\]
	A point of $M_f$ is denoted by \(\widetilde{x}=(\dots,x_{-1};x_0,x_1,\dots)\), where ; separates the positions
	$-1$ and 0. We endow $M_f$ with a metric
	\[
	d(\widetilde{x},\widetilde{y})=\sup\{2^{n}d(x_n,y_n):n\le 0\},
	\]
	which makes $M_f$ compact.
	The \emph{shift} \(\widetilde{f}:M_f\to M_f\),
	\(\widetilde{f}(\dots,x_{-1};x_0,\dots)=(\dots,x_0;f(x_0),\dots)\), is a
	homeomorphism that lifts $f$ via the projection map \(\pi:\widetilde x\in M_f\mapsto x_0\in M\), 
	which is continuous, surjective, and satisfies \(\pi\circ\widetilde{f}=f\circ\pi\).
The map $\pi$ induces a natural bijection between $f$-invariant probability measures $\mu$
and $\widetilde f$-invariant probability measures $\widetilde\mu$,
that preserves ergodicity and the metric entropy \cite{Rohlin-Exactness}.

\medskip
	Now assume that $M$ is a manifold and $f$ is differentiable. We define a {\em bundle} $TM_f$ over \(M_f\)
	with fibers $T_{\widetilde x}M_f:=T_{x_0}M$, so that \(Df\) acts 
	on $TM_f$. See also \cite[Section 1.5]{lima20} for more details.

	\medskip
	\noindent
	{\sc Dominated splitting:}
		An \(\widetilde{f}\)-invariant subset \(\Lambda\subset M_f\) admits a
		\emph{dominated splitting} for \(f\) if there are \(\alpha>0\),
		\(\ell\ge 1\) and a continuous decomposition
		\(T_{\Lambda}M_f=E\oplus F\) such that for all \(\widetilde{x}\in\Lambda\):
		\begin{enumerate}[label=$\circ$,leftmargin=*]
			\item {\sc Invariance:}
			\(Df(E(\widetilde{x}))\subseteq E(\widetilde{f}(\widetilde{x}))\) and
			\(Df(F(\widetilde{x}))\subseteq F(\widetilde{f}(\widetilde{x}))\);
			\item {\sc Uniform angle:}
			\(\angle(E(\widetilde{x}),F(\widetilde{x}))\ge\alpha\);
			\item {\sc Domination:}
			\(\|Df^{\ell}|_{E(\widetilde{x})}\|\cdot
			\|(Df^{\ell}|_{F(\widetilde{x})})^{-1}\|\le 1/2\).
		\end{enumerate}
	
	\medskip
	\noindent
	{\sc Partial hyperbolicity:}
		An endomorphism \(f\) is \emph{partially
			hyperbolic} if $M_f$ has a dominated splitting $TM_f=E\oplus F$ and there are $k\ge 1,\lambda>1$
			such that \(\|(Df^{k}|_{F(\widetilde{x})})^{-1}\|^{-1}\ge\lambda\) for all
			\(\widetilde{x}\in M_f\).
	
	\medskip
	The following theorem justifies the restriction of our study to
	\(\mathbb{T}^{2}\).
	
	\begin{theorem}[{\cite[Theorems~A and B]{LizanaRanter2021}}]
		Every robustly transitive surface endomorphism with $\mathscr C\neq\emptyset$ is
		partially hyperbolic. Moreover, the only orientable surface admitting robustly transitive endomorphisms
		is $\mathbb T^2$.
	\end{theorem}

	\subsection{Entropy}
	
	Let \((M,d)\) be a compact metric space and \(f:M\to M\) continuous. For
	\(x\in M\), \(\varepsilon>0\), \(n\geq 1\), we consider the $(n,\varepsilon)$-\emph{Bowen ball} at $x$ by
	\[
	B(x,n,\varepsilon)=\{y\in M:d(f^{i}x,f^{i}y)<\varepsilon,\text{ for }i=0,\ldots,n-1\}.
	\]
	The topological entropy $h_{\rm top}(f)$ of $f$ is the exponential growth rate of the minimum number of 
	Bowen balls that cover $X$, as $n\to\infty$ and $\varepsilon\to 0$.
	Given an \(f\)-invariant Borel probability measure $\mu$, we write $h_\mu(f)$ for the metric entropy of $\mu$
	with respect to \(f\). By the variational principle, 	
	$h_{\mathrm{top}}(f)=\sup h_\mu(f)$, where the supremum ranges over all invariant probability measures.

	\medskip
	\noindent
	{\sc Measure of maximal entropy (MME):} A $f$-invariant probability measure $\mu$ is a MME for $f$
	if \(h_\mu(f)=h_{\mathrm{top}}(f)\).
	
	
	\medskip
	We will also use the Katok entropy formula. For \(\tau\in(0,1)\), let
	\(N_\mu(n,\varepsilon,\tau)\) denote the minimal number of \((n,\varepsilon)\)-Bowen
	balls covering a set $A$ with $\mu(A)\geq \tau$. 
	
	\begin{theorem}[{\cite[Katok entropy formula]{katok1980}}]\label{thm:katok}
		Let \(f:M\to M\) be continuous, where $M$ is a compact metric space, and let \(\mu\) be ergodic
		\(f\)-invariant. Then
		\[
		h_\mu(f)=\lim_{\varepsilon\to 0}\limsup_{n\to\infty}
		\frac{1}{n}\log N_\mu(n,\varepsilon,\tau)
		=\lim_{\varepsilon\to 0}\liminf_{n\to\infty}
		\frac{1}{n}\log N_\mu(n,\varepsilon,\tau).
		\]
	\end{theorem}
	
The original \cite[Thm. 1.1]{katok1980} assumes $f$ to be a homeomorphism,
but the proof only uses the Shannon-McMillan-Breiman theorem and the definition of $N_\mu(n,\varepsilon,\tau)$,
so it applies to any continuous $f$.

%
%
%

	\subsection{Blenders}\label{ss-blenders}
	
	We now recall the notion of a blender in the non-invertible setting, due to He and Gan \cite{hegan2013}.
	Consider a continuous splitting $T\mathbb T^2=E^c\oplus E^u,$
	with centre  direction $E^c$ and unstable direction $E^u$.
 For every $q\in\mathbb T^2$ and $\alpha>0$, define the unstable cone field
 \begin{align*}
 	C^u_\alpha(q)
 	=
 	\bigl\{(w,v)\in E^c(q)\oplus E^u(q):
 	\|w\|\le \alpha\|v\|\bigr\}.
 \end{align*}
A $C^1$-arc $\gamma\subset\mathbb T^2$ is called a
	$C^u_\alpha$-arc if $T_p\gamma\subset C^u_\alpha(p)$
	for all $p\in\gamma$. Let $Q=I\times J\subset\mathbb T^2$ be a box, where $I=[-r,r]$ and $J=[-s,s]$ are closed
	intervals in \(\mathbb T\). A $C^1$-arc $\gamma\subset Q$ is a $u$-arc of $Q$ if it
	is a $C^u_\alpha$-arc and	 the endpoints of $\gamma$ are exactly $\gamma\cap\bigl([-r,r]\times\{\pm s\}\bigr)$.
	Consider a $C^1$ map $f:Q\to\mathbb T^2$.

\medskip		
\noindent
{\sc Blender:}\label{def:blender}
		The pair $(Q,f)$ is a
		{\em blender} if there are compact sets
		$R_1,R_2\subset{\rm int}(Q)$ such that $f|_{R_i}$ is a
		diffeomorphism onto its image for $i=1,2$ and $Q\subseteq f(R_1)\cup f(R_2)$,
		satisfying:
		\begin{enumerate}[label=(B\arabic*),ref=B\arabic*,leftmargin=*]
			\item\label{B1} $f$ is hyperbolic on $R_1\cup R_2$: there are
			$\theta\in (0,1)$ and $\sigma>1$ such that
			\begin{align*}
					Df(E^c(q))=E^c(f(q))\text{ and }Df\bigl(C^u_\alpha(q)\bigr)\subset C^u_{\theta\alpha}(f(q)),
					 \ \ \forall q\in Q\cap f^{-1}(Q),
			\end{align*}
			and for all $q\in Q$, $w\in E^c(q)$, $v\in C^u_\alpha(q)$ it holds
			\begin{align*}
				\|Df(w)\|\leq \sigma^{-1}\|w\|\ \text{ and }\ \|Df(v)\|\ge\sigma\|v\|.
			\end{align*}
			
			\item\label{B2} There exist two $u$-arcs $\gamma_1,\gamma_2$ of $Q$ such that 
			$f(\gamma_1\cap R_i)\supset\gamma_i$ for $i=1,2$
			and $\gamma_2$ is strictly on the right side of \(\gamma_1\);
			\item\label{B3} Let $V_1$ be the closed region in $Q$ between $\gamma_1$ and
			$\gamma_2$, $V_2$ the closed region of $Q\setminus V_1$ on the right of
			$\gamma_2$, and $R_i'=(R_i\cap V_1)\cup(R_i\cap V_2)$,
			hence $f(R_i')\supset V_i$, $i=1,2$.
			
		\end{enumerate}
Property \eqref{B2} ensures the existence of a hyperbolic saddle fixed point
$p_f\in\gamma_1$ of $f$. Indeed, since $f(\gamma_1\cap R_1)\supset\gamma_1$,
the map \(f|_{R_1}\) has a fixed point in $\gamma_1$, which is a hyperbolic
saddle by \eqref{B1}.
	
	\begin{proposition}[{\cite[Proposition~3.2]{hegan2013}}]
		\label{prop:blender_properties}
		Let $(Q,f)$ be a blender. Then:
		\begin{enumerate}[leftmargin=*]
			\item[{\rm (1)}] $\overline{W^u(p_f,f)}$ contains the subset of $Q$ on the right side of the local unstable manifold $\gamma_1$ of $p_f$.
			\item[{\rm (2)}] There exists a $C^1$ neighbourhood $\mathcal U$ of $f$ such
			that $(Q,g)$ is a blender for every $g\in\mathcal U$. Moreover,
			$p_f$ has a continuation $p_g$ and
			$\overline{W^u(p_g,g)}$ has nonempty interior in $Q$.
		\end{enumerate}
	\end{proposition}

	\subsection{Lima-Obata-Polleti framework}
	In this section, we introduce a theoretical framework to study the dynamics near the critical set. Such a     framework was developed in great generality in \cite{araujo2024symbolic}, under seven assumptions, labeled (A1)–(A7).	The first four are assumptions on the manifold, related to its geometry,
	and are automatically satisfied by $\T^2$. In the sequel, we present the remaining assumptions  \hyperref[A5]{(A5)}--\hyperref[A7]{(A7)}
	which are conditions on the dynamics. Another simplification in comparison to \cite{araujo2024symbolic} 
	is that, since we do not allow discontinuities, the singular set equals
	the critical set $\mathscr C$. 

	The torus $\T^2$ has a canonical trivialization of its tangent bundle, induced by translations.
	Hence, we can compare linear maps defined between different tangent spaces.
	More precisely, for $z,w\in\T^2$, let
	$P_{z,w}:T_z\T^2\longrightarrow T_w\T^2$
	be the derivative of the translation $x\mapsto x+(w-z)$ taking $z$ to $w$.
	Given a linear map $A:T_w\T^2\to T_u\T^2$ and arbitrary $z,z'\in\T^2$, we define
	$\widetilde{A}:= P_{u,z'} \circ A \circ P_{z,w}$,
	a linear map from $T_z\T^2$ to $T_{z'}\T^2$. For ease of notation, we will continue using $A$
	to denote $\widetilde{A}$, having in mind that comparison of two such maps will be made assuming
	them to have the same domain and codomain.

	Now we introduce conditions  \hyperref[A5]{(A5)}--\hyperref[A7]{(A7)} .
	Let $f : \T^2 \rightarrow \T^2$ be differentiable, with critical set $\mathscr C$. 
	
	\medskip
	\noindent
	{\sc Regularity of $f$}: There are $a,K > 1$ and $\beta\in (0,1)$ such that for all $z \in \T^2$ with $z, f(z) \notin\mathscr{C}$,
	there is $\min\left\{d(z,\mathscr{C})^a, d(f(z),\mathscr{C})^a \right\}<r(z)<1$ such that for $D_z := B(z, 2r(z))$ and
	$E_z :=B(f(z), 2r(z))$ the following holds:\\
	\begin{enumerate}[label=(A\arabic*),ref=A\arabic*,leftmargin=*]
	\item[(A5)]\label{A5} The restriction of $f$ to $D_z$ is a diffeomorphism onto its image; the inverse 
	branch of $f$ taking $f(z)$ to $z$ is a well-defined diffeomorphism from $E_z$ onto
	its image.
	\item[(A6)]\label{A6} For all $w \in D_z$, it holds $d(z,\mathscr{C})^a\leq \| Df_w \|\leq d(z,\mathscr{C})^{-a}$; for all $u \in E_z$, it holds
	$d(z,\mathscr{C})^a\leq \| Dg_u \|\leq d(z,\mathscr{C})^{-a}$, where $g$ is the inverse branch of $f$ taking $f(z)$ to $z$.
	\item[(A7)]\label{A7} For all $w, u \in D_z,$ it holds $\|Df_w-Df_u \| \leq Kd(w,u)^\beta$;
	for all $w, u \in E_z,$ it holds $\|Dg_w -Dg_u\| \leq Kd(w, u)^\beta$,
	where $g$ is the inverse branch of $f$ taking $f(z)$ to $z$.\\
	\end{enumerate}
	The radius $r(z)$ is a safety radius around $z$ where the behavior of $f$ is controlled; its size
	shrinks at most polynomially fast to zero as $z$ gets close to the critical set. 
	
	\begin{remark}\label{multiplicative constant}
		In practice, it is enough to verify assumption  \hyperref[A6]{(A6)}  up to multiplicative constants.
		As a matter of fact, if it holds with multiplicative constants, then we can multiply the metric by a small parameter and increase $a$ to obtain \hyperref[A6]{(A6)} as stated above. 
		A similar reduction occurs in \hyperref[A7]{(A7)}: if there is $c>0$ such that
		$$ \|Df_w - Df_u\| \leq K d(z, \mathscr C)^{-c} d(w, u)^\beta,$$ 
		for all $w,u\in D_z$,  then we can replace $a,K$ and $r(z)$ to obtain the first inequality in \hyperref[A7]{(A7)}.
	\end{remark} 
	
We focus on a specific class of \(f\)-invariant measures as follows.

	\medskip
	\noindent
	{\sc Adapted measure:}
	An \(f\)-invariant Borel probability measure \(\mu\) is
	\emph{adapted} if
	$	\log d(z,\mathscr C)\in L^1(\mu)$. In particular, \(\mu(\mathscr C)=0\).

	\medskip
	Due to \hyperref[A6]{(A6)}, if $\mu$ is adapted then the conditions of the Oseledets Theorem are satisfied.
	In particular, if $\mu$ is adapted then for $\mu$-a.e. $z \in M$ the Lyapunov exponent 
	$\chi(v) = \lim\limits_{n\rightarrow\infty}
	\frac{1}{n} \log \|Df^n(v)\|$ exists for all $v \in T_z\T^2$. 
	
	\medskip
	\noindent
	{\sc Hyperbolic and expanding measure:}
		Let $\chi > 0$.  An $f$-invariant probability measure
		$\mu$ is {\em $\chi$-hyperbolic} if for $\mu$-a.e. $z \in \T^2$ we have $|\chi(v)| > \chi$ for all $v \in T_z\T^2$.
		We say that $\mu$ is {\em hyperbolic} if it is $\chi$-hyperbolic for some $\chi > 0$.
		Finally, we say that $\mu$ is {\em expanding} if for $\mu$-a.e. $z \in \T^2$ it holds $\chi(v) > 0$ for all $v \in T_z\T^2$.

	The following theorem is an adapted version to our setting of \cite[Thm. 1.8]{araujo2024symbolic}.
	
	\begin{theorem}[\cite{araujo2024symbolic}]
		\label{thm:main}
		Let $f:\T^2\to \T^2$ be a $C^{1+\beta}$ map satisfying  \hyperref[A5]{(A5)}--\hyperref[A7]{(A7)}. For all 
		$\chi > 0$, there is a set $\mathrm{NUH}^\# \subset \T^2_f$, a locally compact countable topological Markov shift $(\Sigma, \sigma)$ and a Hölder continuous map $\pi: \Sigma \to \T^2_f$ such that:
		\begin{enumerate}[leftmargin=*]
			\item[{\rm (1)}] $\pi \circ \sigma = \widetilde{f} \circ \pi$;
			\item[{\rm (2)}] $\widetilde{\mu}[\mathrm{NUH}^\#] = 1$ for every adapted $\chi$-hyperbolic measure $\mu$;
			\item[{\rm (3)}] the restriction $\pi|_{\Sigma^\#}: \Sigma^\# \to \mathrm{NUH}^\#$ is a surjective finite-to-one map.
		\end{enumerate}
	\end{theorem}
	
	Above, the {\em topological Markov shift} associated to an oriented graph $\mathscr G$ with countable vertex set
	$V$ is the pair $(\Sigma,\sigma)$ where
	$\Sigma$ is the symbolic space of $\mathbb Z$--indexed paths on $\mathscr G$
	and $\sigma:\Sigma\to\Sigma$ is the left shift. 
	The {\em regular set} of $\Sigma$ is
$$
\Sigma^\#:=\left\{\underline v\in\Sigma:\exists v,w\in V\text{ s.t. }\begin{array}{l}v_n=v\text{ for infinitely many }n>0\\
v_n=w\text{ for infinitely many }n<0
\end{array}\right\}.
$$
	In \cite{yuriobatapoletti}, the theorem above  was improved for homoclinic classes of measures, and it was deduced a criterion
	for the uniqueness of the MME. We state below a version of this criterion for
	dynamics of expanding type. It is an adaptation of \cite[Theorem F]{yuriobatapoletti}, assuming
	the weaker conditions explained in \cite[Remark 8.1]{yuriobatapoletti}.

	\begin{theorem}[\cite{yuriobatapoletti}]\label{yuriobtapol}
		Let $f:\T^2\to \T^2$ be a $C^{1+\beta}$ map satisfying the assumptions  \hyperref[A5]{(A5)}--\hyperref[A7]{(A7)}.
		Assume that:
		\begin{enumerate}[leftmargin=*]
			\item[{\rm (1)}]  for every open set $U\subset\T^2$, there exists $n=n(U)>0$ such that $\Omega(f)\subset f^n(U)$;
			\item[{\rm (2)}]  for every MME $\mu$, it holds $\mu(\bigcup_{j=0}^n f^j\mathscr{C})<1,$
			for all $n>0$;
			\item[{\rm (3)}]  every MME $\mu$ is adapted and expanding.
		\end{enumerate}
		Then $f$  has at most one MME. Moreover, if $f$ has a fixed point then, when this
		measure exists, it is Bernoulli.
	\end{theorem}

	\section{The Lizana-Ranter class}\label{sec:example}

	In this section, we present the class of endomorphisms introduced by Lizana and Ranter \cite{lizanaranter} that will be the focus of our study.
	 The idea to obtain these maps is to perform a perturbation to the linear expanding endomorphism
	$L(x,y)=(\lambda_1x,\lambda_2y)$ on $\T^2$, where $\lambda_1,\lambda_2\in \mathbb Z$ with 
	$\lambda_2>\lambda_1>1$. 
	
\begin{figure}[H]
		\centering
		\begin{tikzpicture}[scale=1.65]
			
			\draw[->, >=stealth, gray] (-2.5, 0) -- (2.5, 0) node[right, text=black] {$x$};
			
			\draw[dashed, thick, black] (-2.5, -2.5) -- (2.5, 2.5) node[above right, text=black] {$y=x$};
			
			\draw[dotted, thick, gray] (-1, -2.5) -- (-1, 2.5) node[below right, scale=0.8] {$-\epsilon$};
			\draw[dotted, thick, gray] (1, -2.5) -- (1, 2.5) node[below right, scale=0.8] {$\epsilon$};
			\draw[dotted, thick, gray] (-2, -2.5) -- (-2, 2.5) node[below right, scale=0.8] {$-2\epsilon$};
			\draw[dotted, thick, gray] (2, -2.5) -- (2, 2.5) node[below left, scale=0.8] {$2\epsilon$};
			
			\draw[red!50, thick, dashed] (-1, -2.5) -- (1, 2.5) node[pos=0.8, left, text=red!80!red] {$f_0$};
			
			\draw[thick, black] (-0.5, -0.03) -- (-0.5, 0.03);
			\draw[thick, black] (0.5, -0.03) -- (0.5, 0.03);
			\draw[thick] (-0.5, -0.05) -- (0.5, -0.05) node[midway, below=4pt] {$I$};
			
			\draw[thick, green] (-0.5, -0.5) -- (0.5, -0.2);
			\draw[thick, green] plot[smooth, tension=0.7] coordinates {(0.5, -0.2) (1, 0.3) (1.6, 1.6) (2, 2.3)};
			\draw[thick, green] (2, 2.3) -- (2.15, 2.675); 
			\draw[thick, green] plot[smooth, tension=0.7] coordinates {(-2, -2.4) (-1.55, -1.55) (-1, -0.7) (-0.5, -0.5)};
			\draw[thick, green] (-2, -2.4) -- (-2.15, -2.775); 
			
			\fill[green] (-0.5, -0.5) circle (1pt) node[below right, scale=0.8] {$p^1_0$};
			\fill[green] (-1.55, -1.55) circle (1pt) node[above left, scale=0.8] {$p^1_-$};
			\fill[green] (1.6, 1.6) circle (1pt) node[below right, scale=0.8] {$p^1_+$};
			\node[green] at (-2.3, -2.1) {$f_1$};
			
			\draw[thick, blue] (-0.5, 0.2) -- (0.5, 0.5);
			\draw[thick, blue] plot[smooth, tension=0.7] coordinates {(0.5, 0.5) (1, 0.7) (1.45, 1.45) (2, 2.4)};
			\draw[thick, blue] (2, 2.4) -- (2.15, 2.775); 
			\draw[thick, blue] plot[smooth, tension=0.7] coordinates {(-2, -2.3) (-1.4, -1.4) (-1, -0.2) (-0.5, 0.2)};
			\draw[thick, blue] (-2, -2.3) -- (-2.15, -2.675); 
			
			\fill[blue] (0.5, 0.5) circle (1pt) node[above left, scale=0.8] {$p^2_0$};
			\fill[blue] (-1.4, -1.4) circle (1pt) node[below right, scale=0.8] {$p^2_-$};
			\fill[blue] (1.45, 1.45) circle (1pt) node[above left, scale=0.8] {$p^2_+$};
			\node[blue] at (2.3, 2.1) {$f_2$};
		\end{tikzpicture}
		\caption{Graphs of $f_1$ and $f_2$.}\label{figuraf1f2}
\end{figure}
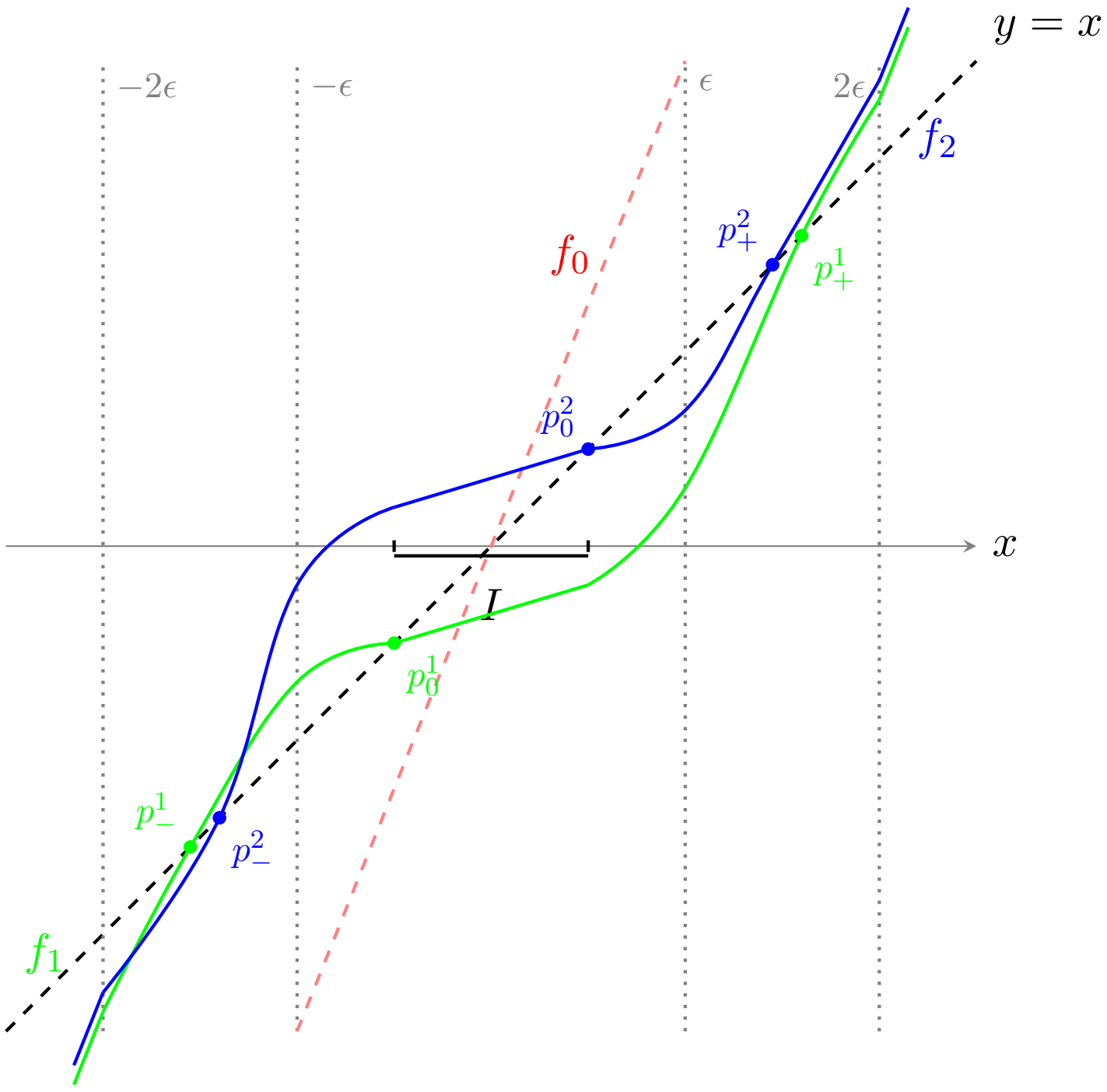

	Let $y_0$ be a fixed point of the map $y \mapsto \lambda_2 y $ on $\mathbb T$, and 
	consider two preimages $y_1,y_2$ of $y_0$ under this map,  different from $y_0$. Let $f_0$ be the function 
	$x\mapsto \lambda_1 x$ on $\mathbb T$. For $\epsilon > 0$ small, let $f_1,f_2$ be perturbations
	of $f_0$ as in Figure \ref{figuraf1f2},  
	given by $C^1$ endomorphisms of degree $\lambda_1$ on $\mathbb T$
	such that for $i=1,2$:
	\begin{enumerate}[leftmargin=*]
		\item $\|f_i-f_0\|_{C^0}<2\epsilon$ and $0 < |f_i'| < 1$ on $(-\epsilon, \epsilon)$;
		\item there are points $-\epsilon < p^1_0 < 0 < p^2_0 < \epsilon$ such that the restriction of 
		$f_i$ to $I = [p^1_0, p^2_0]$ is an affine map and $p^i_0$ is an attracting fixed point of $f_i$;
		\item $f_i$ has two repelling fixed points $p^i_-,p^i_+$ such that $-2\epsilon < p^i_- < p^i_0 < p^i_+ < 2\epsilon$;
		\item $f_i$ restricted to $\mathbb T \setminus (-2\epsilon, 2\epsilon)$ is affine of the form $\lambda_1 x + \beta_i$, where $\beta_i$ is chosen such that its forward orbit by $f_0$, denoted by $\mathcal{O}^+_{f_0}(\beta_i) = \{f^k_0(\beta_i) : k \geq 0\}$, is dense in $\mathbb T$.
	\end{enumerate}
	
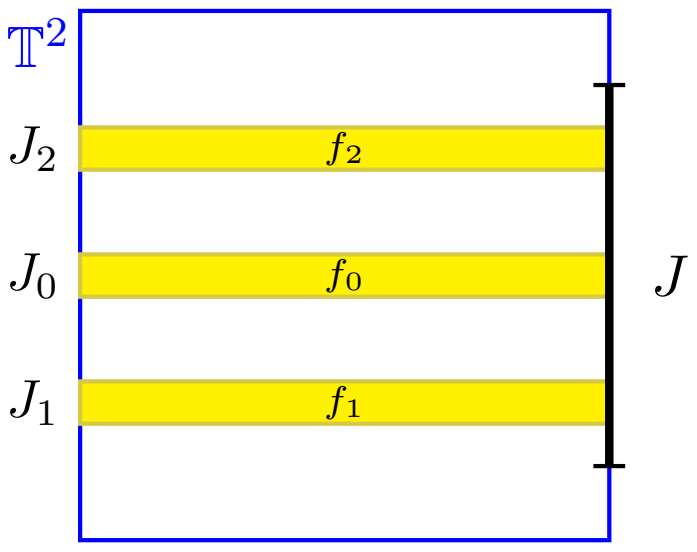
\begin{figure}[H]
		\centering
		\begin{tikzpicture}[scale=.7]
			
			\filldraw[fill=white, draw=blue, thick] (-2.5, -2.5) rectangle (2.5, 2.5);
			\node[blue, left] at (-2.4, 2.2) {$\mathbb{T}^2$};
			
			\filldraw[fill=yellow, draw=yellow!80!black, thick] (-2.5, -1.4) rectangle (2.5, -1);
			\node[black] at (0, -1.2) {\tiny{$f_1$}};
			\node[left, black, font=\small] at (-2.5, -1.2) {$J_1$};
			
			\filldraw[fill=yellow, draw=yellow!80!black, thick] (-2.5, -0.2) rectangle (2.5, 0.2);
			\node[black] at (0, 0) {\tiny{$f_0$}};
			\node[left, black, font=\small] at (-2.5, 0) {$J_0$};
			
			\filldraw[fill=yellow, draw=yellow!80!black, thick] (-2.5, 1) rectangle (2.5, 1.4);
			\node[black] at (0, 1.2) {\tiny{$f_2$}};
			\node[left, black, font=\small] at (-2.5, 1.2) {$J_2$};
			
			\draw[ultra thick, black] (2.5, -1.8) -- (2.5, 1.8);
			\draw[thick, black] (2.35, -1.8) -- (2.65, -1.8); 
			\draw[thick, black] (2.35, 1.8) -- (2.65, 1.8);   
			\node[right, black, font=\bfseries] at (2.7, 0) {$J$};
			
		\end{tikzpicture}
		\caption{Representantion of the $R_*$ strips.}\label{fig2}
	\end{figure}

\noindent
We can assume $|f_i'| < \lambda_1'$, for some $\lambda_1'\in (\lambda_1,\lambda_2)$ close to $\lambda_1$.	
Now, choose four closed small intervals $J,J_0,J_1,J_2$, see Figure~\ref{fig2}, such that:
\begin{enumerate}[label=$\circ$,leftmargin=*]
 \item $J,J_0$ are centered at $y_0$, $J_1$ is centered at $y_1$, and $J_2$ is centered at $y_2$;
 \item $J_0,J_1,J_2$ are pairwise disjoint and contained in $J$;
 \item $\lambda_2 J_i$ contains $J$ for $i = 0,1,2$.
\end{enumerate}
Let $R_J = \mathbb T\times J$ and $R_i = \mathbb T\times J_i$ for $i=0,1,2$, and define  
$f : \mathbb{T}^2 \rightarrow \mathbb T$ by the $C^1$ homotopy map:
	\[
	f(x,y) = f_y(x) := 
	\begin{cases}
		f_i(x), & \text{ if }(x, y) \in R_i, \ i = 0, 1, 2,\\
		f_0(x), &\text{ if }(x, y) \in \mathbb{T}^2 \setminus R_J.
	\end{cases}
	\]

\noindent

Finally, define $F:\mathbb{T}^2\rightarrow\mathbb{T}^2$ by
$$F(x,y)=(f_y(x) , \lambda_2 y ).
$$ 
The map $F$ is a partially hyperbolic endomorphism containing a blender \cite{lizanaranter}.
By Proposition \ref{prop:blender_properties}, there exists a $C^1$ neighborhood $\mathcal{U}$ of $F$
such that every $G\in \mathcal{U}$  has a blender and a hyperbolic saddle point $p_G$ contained in the blender.

\subsection{Critical Points}
To conclude the construction, we perturb $F$ locally to introduce critical points, so
that partial hyperbolicity and the blender structure are preserved \cite{lizanaranter}.
	
\begin{figure}[H]
		\centering
			\begin{tikzpicture}[scale=1.1, line cap=round, line join=round]
			
			
			\draw[thick] (-2.0,0) -- (2.0,0);
			
			\draw[thick]
			(-1.05,0)
			.. controls (-0.85,0) and (-0.72,1.35) .. (0,1.35)
			.. controls (0.72,1.35) and (0.85,0) .. (1.05,0);
			
			\draw[dotted, thick] (0,-0.12) -- (0,1.7);
			
			\draw[thick] (-1.05,-0.06) -- (-1.05,0.06);
			\draw[thick] (1.05,-0.06) -- (1.05,0.06);
			
			\node[below] at (-1.1,-0.05) {$-t$};
			\node[below] at (1.05,-0.05) {$t$};
			\node at (0.55,1.45) {$\psi$};

			
			\draw[dotted, thick] (2.8,0.3) -- (6.4,0.3);
			\draw[dotted, thick] (4.6,-0.75) -- (4.6,1.7);
			
			\draw[thick]
			(3.65,0.3)
			.. controls (3.85,0.3) and (3.85,-0.35) .. (4.05,-0.35)
			.. controls (4.30,-0.35) and (4.30,1.35) .. (4.6,1.35)
			.. controls (4.90,1.35) and (4.90,-0.35) .. (5.15,-0.35)
			.. controls (5.35,-0.35) and (5.35,0.3) .. (5.55,0.3);
			
			\draw[thick] (3.65,0.24) -- (3.65,0.36);
			\draw[thick] (5.55,0.24) -- (5.55,0.36);
			
			\node[below] at (3.45,0.25) {$-s$};
			\node[below] at (5.6,0.25) {$s$};
			\node at (5.05,1.4) {$\varphi'$};
			
		\end{tikzpicture}
	
		\caption{The graphs of $\psi$ and $\varphi^\prime$.}
		\label{fig:graficodocritico}
	\end{figure}
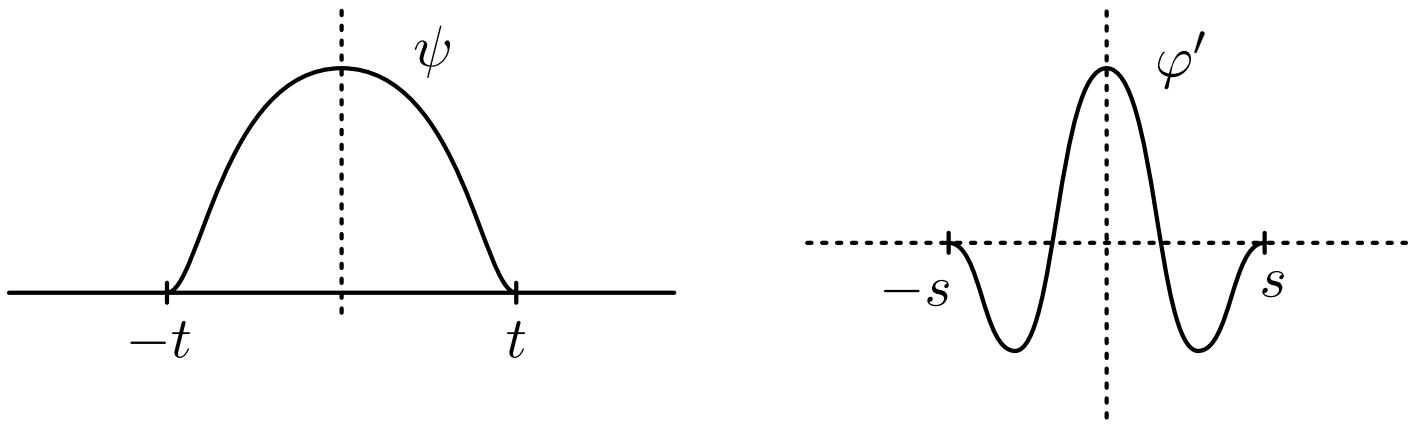

Given $(a,b)\not\in R_J$ and $s,t>0$ small, let $B_{s,t}$ be the box centered at $(a,b)$
with side lengths $s$ and $t$. Consider two $C^\infty$ maps 
$\psi : \mathbb{R} \to \left[0, \lambda_1 + \frac{1}{2}\right]$ and
$\varphi : \mathbb{R} \to \mathbb{R}$ as shown in Figure \ref{fig:graficodocritico} (the figure shows
$\varphi'$) satisfying:
	\begin{enumerate}[label=$\circ$,leftmargin=*]
		\item $\psi$ is even and $\lambda_1 < \psi(0) < \lambda_1 + \frac{1}{2}$;
		\item $\varphi(0) = 0$, $\varphi'$ is even with $\varphi'(0) = \max\varphi' = 1$ and $\min\{\varphi^\prime\} 
		\geq -\frac{\lambda_2-\lambda_1}{\lambda_1+1}$;
		\item $\varphi''(x) \neq 0$ whenever $\varphi'(x) = \frac{\lambda_1}{N}$, where $N=\max\psi $.
	\end{enumerate}
	
\noindent
Note that $\psi$ attains its maximum at the origin, i.e. $N= \psi(0)$, and 
$0$ is the unique critical point of $\psi$ on $(-t,t)$. While \cite{lizanaranter} only
requires the first two conditions, we add the third condition in order to 
give a satisfactory geometric description of the critical set.
	
Let 	
\begin{align}
		\phi(x, y) =
		\begin{cases}
			\varphi(x - a)\psi(y - b) & \text{, if } (x,y)\in B_{s,t}, \\
			0 & \text{, otherwise}
		\end{cases}
	\end{align}	
and define $F_{s,t} : \mathbb{T}^2 \to \mathbb{T}^2$ by 
	\begin{align}
		F_{s,t}(x, y) = (f_y(x) - \phi(x, y), \lambda_2 y)\label{lizanranterexample}
		\end{align}
which is a perturbation of $F$ supported in $B_{s,t}$.
Since $B_{s,t}\cap R_J=\emptyset$, we have that  
$F_{s,t}(x, y) = (\lambda_1 x - \phi(x, y), \lambda_2 y)$ on $B_{s,t}$.	
	
	For ease of notation, we will denote $\varphi(x - a)$ and $\psi(y - b)$ 
	simply by $\varphi(x)$ and $\psi(y)$, respectively.
	Note that the derivative of $F_{s,t}$ restricted to $B_{s,t}$ is given by
		\begin{equation}\label{formula-derivative}
			DF_{s,t}(x,y) = \begin{bmatrix} \lambda_1 - \varphi'(x)\psi(y) & -\varphi(x)\psi'(y) \\ 0 & \lambda_2 \end{bmatrix}.
		\end{equation}

Consider $A(x,y)=\lambda_1 - \varphi'(x)\psi(y)$ and $C(x,y)=-\varphi(x)\psi'(y)$. Clearly, outside \(B_{s,t}\) we have 
		$\|DF_{s,t}\|\approx\lambda_2<\lambda_1\lambda_2.$ By the properties of $\psi$ and $\varphi^\prime$ we have
		\begin{align*}
		-\dfrac{1}{2}=	\lambda_1-\left(\lambda_1+\dfrac{1}{2}\right)\leq A(x,y)\leq\lambda_1+\left(\lambda_1+\dfrac{1}{2}\right)\frac{\lambda_2-\lambda_1}{\lambda_1+1}<\lambda_2.
		\end{align*}
Moreover, since \(\varphi(0)=0\) and $|\varphi'|\le K$ with $K=\max\{1,(\lambda_2-\lambda_1)/(\lambda_1+1)\}$, it follows $\|\varphi\|_{C^0}\le Ks$,  hence $\|C\|_{C^0}
		=
		\|\varphi\,\psi'\|_{C^0}
		\le Ks\,\|\psi'\|_{C^0}.$
		Taking \(s>0\) sufficiently small, we get $\lambda_2+|C(x,y)|<\lambda_1\lambda_2.$
		Consequently,	$\|DF_{s,t}\|_{C^0}<\lambda_1\lambda_2.$

\subsection{Geometric description of the critical set}

Now we will give a geometric description of the critical set of $F_{s,t}$ for small $s,t$
(recall that we are assuming $a=b=0$ for simplicity).
To facilitate the notation, we will denote $F_{s,t}$ by $F$ and its critical set by $\mathscr C$.
Recall that a $C^1$ simple closed curve $\gamma:[0,1]\to \mathbb T^2$ is {\em regular}
if $\gamma'(t)\neq 0$ for all $t\in [0,1]$.

	\begin{theorem}\label{criticalsetnear}
		For all $\varepsilon>0$, there is a $C^2$ neighborhood $\mathcal{U}$ of $F$ such 
		that, for every $G\in \mathcal{U},$ its critical set $\mathscr C_G$
		is a regular simple closed curve that is $\varepsilon$-close to $\mathscr C$ in the Hausdorff distance.
	\end{theorem}
	
\begin{figure}[H]
		
		\begin{tikzpicture}[scale=1.8]
			\fill[gray!5] (-1.5, -1.2) rectangle (1.5, 1.2);
			\draw[dashed, gray] (-1.5, -1.2) rectangle (1.5, 1.2);
			\node[below, black] at (1.5, -1.2) {$(s, -t)$};
			\node[above, black] at (1.5, 1.2) {$(s, t)$};
			\node[above, black] at (-1.5, 1.2) {$(-s, t)$};
			
			\draw[->, >=stealth, semithick] (-1.8, 0) -- (1.8, 0) node[right] {$x$};
			\draw[->, >=stealth, semithick] (0, -1.5) -- (0, 1.5) node[above] {$y$};
			
			\draw[thick, blue, smooth] (0,0) ellipse (1cm and 0.8cm);
			\node[blue] at (.8, 0.75) {$\mathscr{C}$};

			\fill[black] (1, 0) circle (0.7pt) node[below right] {$x_0$};
			\fill[black] (-1, 0) circle (0.7pt) node[below left] {$-x_0$};
			
			\fill[black] (0, 0.8) circle (0.7pt) node[above right] {$y_0$};
			\fill[black] (0, -0.8) circle (0.7pt) node[below right] {$-y_0$};	
			
		\end{tikzpicture}
		\caption{Critical set $\mathscr C$ of $F$.}
		\label{critical curve of F}
	\end{figure}
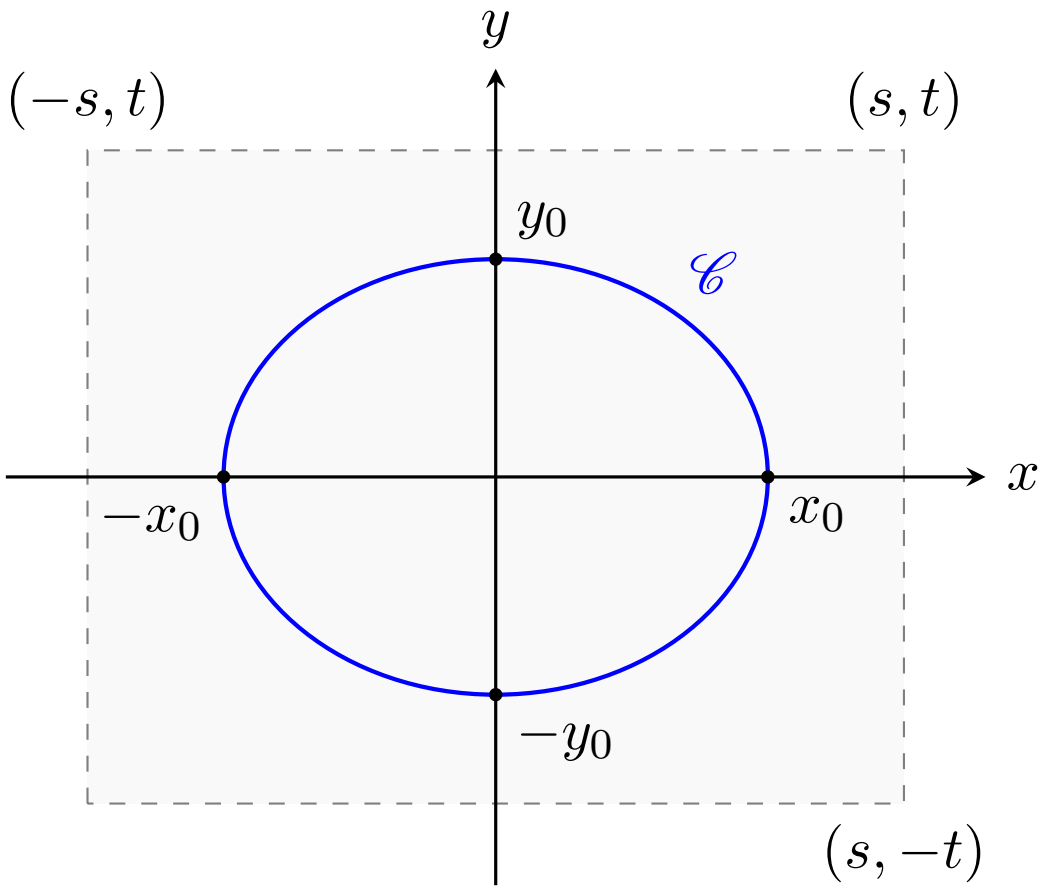

	In particular, $\mathscr C$ is a regular simple closed curve, Figure~\ref{critical curve of F}. The remaining of this section is devoted
	to prove the preceding theorem. 

	\begin{proposition}\label{critical one dimensional}
		For all $\varepsilon>0$, there is a $C^2$ neighborhood $\mathcal{U}$ of $F$ such that, 
		for every $G\in \mathcal{U},$ its critical set $\mathscr C_G$ is a regular closed curve that is $\varepsilon$-close to $\mathscr C$ in the Hausdorff distance.
	\end{proposition}
	
	\begin{proof}
		Define $h=h_F: \mathbb{T}^2 \to \mathbb{R}$ by $h(x,y) := \det DF_{(x,y)}= \lambda_2[\lambda_1 - \varphi'(x)\psi(y)]$, whose gradient is
		$$ \nabla h(x,y) = -\lambda_2 \big(\varphi''(x)\psi(y), \varphi'(x)\psi'(y)\big). $$
		We claim that $0$ is a regular value of $h$. By contradiction, 
		suppose there is $(x,y) \in \mathscr{C}$ such that $\nabla h(x,y) = (0,0)$, i.e.
		$\varphi''(x)\psi(y)=\varphi'(x)\psi'(y)=0$.
		Since $(x,y) \in \mathscr{C}$, we have $\varphi'(x)\psi(y)=\lambda_1>0$, hence $\varphi'(x),\psi(y)>0$.
		Therefore $\varphi''(x)=\psi'(y)=0$. Among the points where $\psi'$ vanishes, $\psi>0$ only for $y=0$,
		hence $\psi(y)=\psi(0)>\lambda_1$. Among the points where $\varphi''$ vanishes, 
		$\varphi'(x)>0$ only for $x=0$, hence $\varphi'(x)=1$. But then $\varphi'(x)\psi(y)=\psi(0) > \lambda_1$,
		a contradiction. Thus, $0$ is a regular value of $h$, and so $\mathscr{C} = h^{-1}(0)$
		is a smooth compact curve. In particular, there is $\alpha>0$ such that $\|\nabla h\|>\alpha$ on $\mathscr C$.

		Now we prove similar properties when $G$ is close to $F$ in the $C^2$ topology. 
		Fix $\varepsilon>0$ small, and let $V=\{z\in \mathbb T^2:d(z,\mathscr C)<\varepsilon\}$.
		For $\delta\ll\varepsilon$, if $d_{C^2}(F,G)<\delta,$ then for $h_G:=\det DG$ the maps
		$\nabla h_G,\nabla h$ are $C^0$ close, thus
		$$\|\nabla h_G\|>\tfrac{\alpha}{2}\text{ on }V\text{ and }h_G^{-1}(0)\subset V.$$
		This proves the proposition.
	\end{proof}
	
	The following result proves that the critical set of any $G$ in a small $C^2$ neighborhood of $F$ is a closed simple curve.


	\begin{proposition}\label{jordancurve}
		For all $\varepsilon>0$, there is a $C^2$ neighborhood $\mathcal{U}$ of $F$ such that, 
		for every $G\in \mathcal{U}$, its critical set $\mathscr{C}_G$ is simple.
	\end{proposition}
	
	\begin{proof}
		First, we prove the statement for the critical set $\mathscr{C}$. 
		Each $(x,y)\in \mathscr C$ necessarily satisfies $\varphi'(x),\psi(y)>0$.
		Assume $(x,0)\in\mathscr C$. Then $\varphi'(x)=\lambda_1/N\in (0,1)$, which has 
		two solutions $\pm x_0$ with $x_0>0$. We also obtain that:
		\begin{enumerate}[label=$\circ$,leftmargin=*]
		\item If $|x|>x_0$, then $\mathscr C\cap (\{x\}\times [-s,s])=\emptyset$:
		if $(x,y)\in \mathscr C$, then $\psi(y)=\lambda_1/\varphi'(x)>N$, a contradiction. 
		\item If $|x|<x_0$, then $\mathscr C\cap (\{x\}\times [-s,s])$ consists of two points:
		$(x,y)\in\mathscr C$ iff $\psi(y)=\lambda_1/\varphi'(x)\in (0,N)$, which
		has exactly two solutions $\pm y$.	
		\end{enumerate}	
		This description shows that $\mathscr{C}$ is a simple closed curve, made of the union of two graphs, 
		one above the $x$-axis and one below. By Proposition~\ref{critical one dimensional}, 
		$\mathscr{C}_G$ is also a simple closed curve.
	\end{proof}
	
	The proof of Theorem \ref{criticalsetnear} follows from Propositions \ref{critical one dimensional} and \ref{jordancurve}.

	\subsection{A revisited theorem}
	
	In this section, we improve \cite[Theorem 1.1]{lizanaranter}, a result by Lizana and Ranter.  They proved that $F$ has a $C^1$ neighborhood
	where every map is a transitive partially hyperbolic endomorphism, displaying critical points,
	homotopic to an expanding linear endomorphism. We prove something a little bit stronger, 
	each such map
	is topologically exact. Let $p_G$ be a hyperbolic saddle
	fixed point of $G$ in the blender. Recall the following result that will be used later. 
	
	\begin{lemma}[{\cite[Lemma 3.5]{lizanaranter}}]\label{robustezintersecao}
		If $G$ is $C^1$ close to $F$, then for every $x \in \mathbb T$ it holds,
		$$W^s_{\rm loc}(p_G,G) \cap \left( \bigcup_{k \geq 0} G^k(\{x\} \times J) \right) \neq \emptyset.$$
		Furthermore, for every $u$-arc $\gamma$ it holds,
		$$W^s_{\rm loc}(p_G,G) \cap \left( \bigcup_{n \geq 0} G^n(\gamma) \right) \neq \emptyset.$$
	\end{lemma}
	
	Let us prove now a revisited version of \cite[Theorem 1.1]{lizanaranter}.
	\begin{theorem}
		\label{revisitedtheoremb}
		If $G$ is $C^2$ close to $F$, then $G$ is a topologically exact partially hyperbolic endomorphism,
		displaying critical points, and homotopic to an expanding linear endomorphism. 
	\end{theorem}
	
	\begin{proof}
		Let $U\subset\mathbb{T}^{2}$ be a nonempty open set.
		Consider an $u$-arc $\gamma$ contained in $U$, see Section \ref{ss-blenders}. By Lemma~\ref{robustezintersecao}, there exist an integer $n_{1}\ge 0$ and a connected component $\gamma_{0}$ of $G^{n_{1}}(\gamma)$ such that $\gamma_{0}$ is a $u$-arc intersecting $W^{s}_{\mathrm{\rm loc}}(p_{G},G)$ transversally.
		
		The set $\bigcup_{k=0}^{n_{1}} G^{-k}(\mathscr{C}_{G})$ is a finite union of nowhere dense closed curves. 
		Hence we can choose a smaller $u$-arc $\widehat{\gamma}\subset\gamma$ and an open tubular neighbourhood $V\subset U$ of $\widehat{\gamma}$ such that $G^{k}(V)\cap\mathscr{C}_{G}=\emptyset$ for all $0\le k \le n_{1}$. Since $V$ and its forward iterates up to time $n_1$  avoid the critical set, the restriction $G^{n_{1}}|_{V}$ is a local diffeomorphism onto its image. Consequently, $G^{n_{1}}(V)$ is an open set containing the transversal intersection of $G^{n_{1}}(\widehat{\gamma})$ with $W^{s}_{\mathrm{\rm loc}}(p_{G},G)$.
		
		By the inclination lemma, the forward iterates of the open set $G^{n_{1}}(V)$ accumulate on the strong unstable manifold $W^{u}(p_{G},G)$. Item (1) of  Proposition~\ref{prop:blender_properties} guarantees that $\overline{W^{u}(p_{G},G)}$ has nonempty interior inside the blender $Q$. Hence, there exists $n_{2}\in\mathbb{N}$ such that 
		$G^{n_{2}+n_{1}}(V)\cap (\overline{W^{u}(p_{G},G)} \cap Q)$ 
		contains a nonempty open set $W$.
		
		Note that the uniform expansion of $G$  in $\mathbb{T}^2\setminus (R_J\cup B_{s,t})$ and
		the fact that the closure of $W^{u}(p_G,G)$ has nonempty interior allow us to
		assume that the image of $W$ by a large iterate of $G$
		is the whole surface $\mathbb{T}^{2}$, for every such $G$. Indeed, by 
		expansion in the vertical direction, we can conclude that a  finite number of iterates of 
	        $W$ will cover  an open set of the form $I_1\times \mathbb T$. 
	        Outside $Q\cup B_{s,t}$ and in $\mathbb T\times J_0$ we also have  expansion in the horizontal direction,
	        hence there exists \(n_{3}\in\mathbb{N}\) such that
		\(G^{n_{3}}(W)=\mathbb{T}^{2}\). Taking \(N=n_{1}+n_{2}+n_{3}\) we obtain that
		\[
		G^{N}(U)=G^{n_{3}}\bigl(G^{n_{1}+n_{2}}(U)\bigr)
		\supset G^{n_{3}}(W)=\mathbb{T}^{2}.
		\]
		Therefore, $G$ is topologically exact.
	\end{proof}

	\section{Proof of the  \hyperref[maintheorem]{Main Theorem}}\label{section4}

In this section, we prove the  \hyperref[maintheorem]{Main Theorem}. Recall that $F=F_{s,t}$ is as constructed in
Section \ref{lizanranterexample}, and
let $\mathcal U$ be the ball of center $F$ and radius $\delta$ in the $C^2$ topology.
We begin by controlling the decay of the derivative near the critical set.
To avoid confusion on the expression $DG^{-1}$, let us uniformize notation:
when referring to the inverse of $DG_w$, we will write $(DG_w)^{-1}$;
when referring to the derivative at $w$ of an inverse branch $H$ of $G$, we will write $DH_w$.
These expressions are related by the equality $(DG_w)^{-1}=DH_{G(w)}$.

	\begin{proposition}\label{slowrecurre neighbor}
		The following holds for $\delta>0$ small. For all $G\in \mathcal{U},$ there is $K_G>0$ such that
		$$
		\|(DG_z)^{-1}\|\le  K_G d(z, \mathscr{C}_G)^{-1},\ \text{ for all }z \in \mathbb{T}^2.
		$$
	\end{proposition}

	\begin{proof}
		Since $\|(DG_z)^{-1}\|$ is continuous and explodes only when $z$ approaches $\mathscr C_G$,
		it is enough to prove the estimate inside $V=\{z\in\mathbb T^2:d(z,\mathscr C_G)<\varepsilon\}$ 
		for some $\varepsilon>0$. Recall that $\mathscr C_G=h_G^{-1}(0)$ where $h_G=\det DG$ and
		$h=\det DF$.
		
		We first prove the inequality for $F$.	For $z\in V$, let $\widetilde z$ be its closest projection on $\mathscr{C}$, so 
		that $d(z, \mathscr{C}) = d(z, \widetilde z)$. Let $v_z= \frac{z - \widetilde z}{\|z - \widetilde z\|}$
		be the unit normal vector to $\mathscr{C}$ at $\widetilde z$, see Figure \ref{figure-normal}.
		Since this vector is orthogonal to $\mathscr C$ at $\widetilde z$, we have 
		$v_z = \pm \frac{\nabla h(\widetilde z)}{\|\nabla h(\widetilde z)\|}$, hence
		$$
		\left|\frac{\partial h}{\partial v_z}(\widetilde z)\right| = \left| \langle \nabla h(\widetilde z), v_z \rangle \right|
		= \left| \left\langle \nabla h(\widetilde z), \frac{\nabla h(\widetilde z)}{\|\nabla h(\widetilde z)\|} \right\rangle \right| 
		= \|\nabla h(\widetilde z)\|>\alpha>0.
		$$
		
		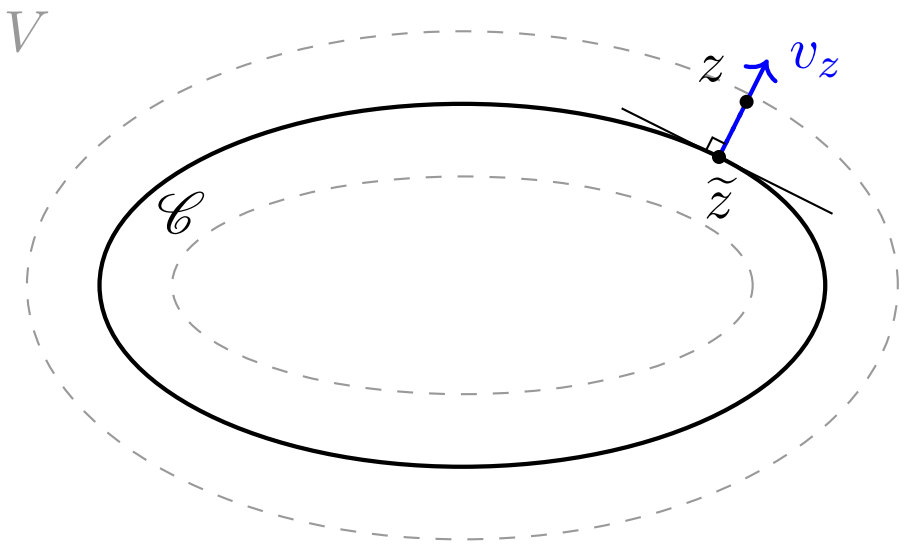
\begin{figure}[H]
			
			\centering
			\begin{tikzpicture}[scale=1.2]
				
				\draw[thick, black] (0,0) ellipse (2cm and 1cm);
				\node[black] at (-1.55, 0.4) {$\mathscr{C}$};
				
				\draw[dashed, gray!80] (0,0) ellipse (2.4cm and 1.4cm);
				\draw[dashed, gray!80] (0,0) ellipse (1.6cm and 0.6cm);
				\node[gray!80] at (-2.4, 1.4) {$V$};
				
				\coordinate (zF) at (1.414, 0.707);
				
				\coordinate (N) at (0.447, 0.894);
				\coordinate (T) at (-0.894, 0.447);
				
				\coordinate (z) at ($(zF) + 0.34*(N)$);
				
				\draw[thin, black] ($(zF) - 0.7*(T)$) -- ($(zF) + 0.6*(T)$); 
				
				\draw[dotted, thick] (zF) -- (z);
				
				\draw[->, thick, blue] (zF) -- ($(zF) + 0.6*(N)$) node[right] {$v_z$};
				
				\fill (zF) circle (1.1pt) node[below] {$\widetilde z$};
				\fill (z) circle (1.1pt) node[above left] {$z$};
				
				\draw[thin, black] ($(zF) + 0.08*(N)$) -- ($(zF) + 0.08*(N) + 0.08*(T)$) -- ($(zF) + 0.08*(T)$);

			\end{tikzpicture}
			\caption{Normal vector $v_z$.}\label{figure-normal}
		\end{figure}


		Now consider $G$ in a small $C^2$ neighborhood of $F$. Then $h_G$ is $C^1$-close to $h$. By Theorem \ref{criticalsetnear}, $\mathscr{C}_G = h_G^{-1}(0)$ is a regular closed curve $\varepsilon$-close to $\mathscr{C}$ in the Hausdorff distance. 
For small $\delta>0$, we have $\|\nabla h_G(z)\| \ge \frac{\alpha}{2} > 0$ for all 
$z \in \mathscr{C}_G$. Since $G$ is $C^2$, its gradient $\nabla h_G$ is uniformly continuous on $\mathbb{T}^2$,
then there is $\theta=\theta(G) > 0$ such that for any $w \in \mathscr{C}_G$
and $z$ such that $d(z,w) < \theta$, the directional derivative at $z$ along
the normal vector $v_{G,w} =\frac{\nabla h_G(w)}{\|\nabla h_G(w)\|}$ satisfies
		$$ \left|\frac{\partial h_G}{\partial v_{G,w}}(z)\right| = \left| \langle \nabla h_G(z), v_{G,w} \rangle \right| \ge\frac{\alpha}{4}\cdot $$
Fix $z$ in this way. Letting $z_G \in \mathscr{C}_G$ be the closest point to $z$,
		we have $v_{G,z_G} = \frac{z - z_G}{\|z - z_G\|}$. 
		Writing $t=d(z,z_G)$, the Mean Value Theorem applied to $h_G$ along the segment from $z_G$ to $z$ gives
		\begin{align*}
			h_G(z) = h_G(z_G) + \frac{\partial h_G}{\partial v_{G,z_G}}(\xi)t
		\end{align*}
		for some $\xi \in [z, z_G]$. Recalling that $h_G(z_G)=0$, it follows that
		\[
		|h_G(z)| = \left|\frac{\partial h_G}{\partial v_{G,z_G}}(\xi)\right| t \ge \frac{\alpha}{4} d(z, \mathscr{C}_G).
		\]
		Hence,
		\[
		\|(DG_z)^{-1}\|^{-1} = \frac{|h_G(z)|}{\|DG_z\|} \ge \frac{\alpha}{4\|DG\|_ {C^0}} d(z, \mathscr{C}_G)
		\]
		and so the proof is complete.
	\end{proof}

Let us recall the Quantitative Inverse Function Theorem, see e.g. \cite{lang1993}.

\begin{theorem}[Quantitative Inverse Function Theorem]\label{IFT}
Let $U \subset \mathbb{T}^2$ be an open set containing $z_0$, 
and let $f: \mathbb{T}^2 \to \mathbb{T}^2$ be a $C^1$ map. Assume that $Df_{z_0}: \mathbb{R}^2 \to \mathbb{R}^2$ is invertible, and let $M = \|Df_{z_0}^{-1}\|$. 
Fix $r > 0$ such that $\overline{B(z_0, r)} \subset U$ and
$$ \|Df_z - Df_{z_0}\| \le \frac{1}{2M},\ \ \forall z \in \overline{B(z_0, r)}.$$
Then $f$ is injective on $\overline{B(z_0, r)}$ with $f(B(z_0, r))\supset B(f(z_0),\frac{r}{2M})$,
and the inverse branch $f^{-1} : B\left(f(z_0), \frac{r}{2M}\right) \to B(z_0, r)$ is continuously differentiable
with uniformly bounded derivative. 
		\end{theorem}

\begin{proposition}\label{a5a7robustness}
The following holds for $\delta>0$ small. Every $G\in \mathcal{U}$ satisfies \hyperref[A5]{(A5)}--\hyperref[A7]{(A7)}.\label{a5a7}
	\end{proposition}

	\begin{proof}
		Fix $G\in \mathcal U$, and write $K,\mathscr C$ for $K_G,\mathscr C_G$. 
		Far from $\mathscr C$, the maps $G,G^{-1}$ have uniform $C^2$ bounds, hence assumptions 
		\hyperref[A5]{(A5)}--\hyperref[A7]{(A7)} hold. 
		Therefore, we can reduce our analysis to points in a neighborhood of $\mathscr C$. 
		We will also check the assumptions modulo multiplicative constants, which can be absorbed increasing $a$,
		see Remark \ref{multiplicative constant}.
		We fix the following notation:
		\begin{enumerate}[label=$\circ$,leftmargin=*]
			\item $\|(DG_z)^{-1}\| \leq K d(z,\mathscr{C})^{-1}$ for all $z\not\in\mathscr C$, 
			by Proposition \ref{slowrecurre neighbor}.
			\item $G$ is $C^2$, hence there is $L > 0$ such that $\|DG_z - DG_w\| \le L \|z - w\|$ for all $z,w\in\mathbb T^2$.
		\end{enumerate}
		We can increase $K$, if necessary, to have $KL>1$. 
		
		We begin verifying \hyperref[A5]{(A5)}. 
		Fix $z \in B_{s,t}\setminus \mathscr{C}$, and define $r_1(z) := \tfrac{1}{2KL} d(z,\mathscr{C})$.
		Then $r_1(z)<\tfrac{1}{2} d(z,\mathscr{C})$ and so $B(z,r_1(z))\cap \mathscr C=\emptyset$. 
		Set $M= \|(DG_z)^{-1}\|$, so that $Md(z,\mathscr C)\leq K$.
		For $w\in B(z,r_1(z))$, we have
		$$
		\|DG_z - DG_w\| \le L \|z - w\|\leq Lr_1(z)=\frac{d(z,\mathscr C)}{2K}\leq\frac{1}{2M}\cdot
		$$
		By Theorem \ref{IFT}, the restriction of $G$ to $B(z,r_1(z))$ is a diffeomorphism onto its image, and this image 
		contains the open ball with center $G(z)$ and radius
		$$
		\frac{r_1(z)}{2M} = \frac{d(z,\mathscr C)}{4KLM}\geq \frac{1}{4K^2L} d(z,\mathscr{C})^2.
		$$
		We define $r(z) := \frac{1}{8K^2L} d(z,\mathscr{C})^2$. Clearly, $2r(z)<r_1(z)$, hence the  estimates above hold in $B(z,2r(z))$. Thus, \hyperref[A5]{(A5)} holds with multiplicative constants for $a=2$.
		
		Next, we verify assumption \hyperref[A6]{(A6)}. Since $\|DG\|\approx \lambda_2$ near $\mathscr C$,
		the first two inequalities of  \hyperref[A6]{(A6)} are direct, so we focus in the other two.
		Notice that $2r(z)<\tfrac{1}{2}d(z,\mathscr C)$, 
		hence $d(D_z,\mathscr C)>\frac{1}{2} d(z, \mathscr{C})$.
		Let $H$ be the inverse branch of $G$ taking $G(z)$ to $z$. Fix $u \in E_z$ and let $w = H(u) \in D_z$.
		Then $DH_u = (DG_w)^{-1}$ and so by Proposition~\ref{slowrecurre neighbor} we have
		$$
		\|DH_u\| = \|(DG_w)^{-1}\| \leq K d(w,\mathscr{C})^{-1} <  2K d(z,\mathscr{C})^{-1}.
		$$
		For the lower bound, just note that
		\begin{align*}
			\|DH_u\| = \|(DG_w)^{-1}\| \ge \|DG_w\|^{-1} \ge \|DG\|_{C^0}^{-1}.
		\end{align*}
		Thus,  \hyperref[A6]{(A6)} is verified.
		
		Finally, we check \hyperref[A7]{(A7)}. The H\"older property for $DG$ is direct, since $G$ is actually $C^2$.
		We estimate the Lipschitz constant for $DH$. 
		Recall that the identity $A^{-1} - B^{-1} = A^{-1}(B - A)B^{-1}$ holds for invertible matrices. Given $u_1, u_2 \in E_z$, let $w_1 = H(u_1)$ and $w_2 = H(u_2)$. Then
		\begin{align*}
			\|DH_{u_1} - DH_{u_2}\| &= \|(DG_{w_1})^{-1} - (DG_{w_2})^{-1}\| \\
			&\leq \|(DG_{w_1})^{-1}\| \cdot \|(DG_{w_2})^{-1}\| \cdot \|DG_{w_1} - DG_{w_2}\| \\
			& \leq \left[2Kd(z,\mathscr C)^{-1}\right]^2\cdot L\|w_1-w_2\|.
		\end{align*}
		By the Mean Value Inequality and \hyperref[A6]{(A6)},
		\begin{align*}
			\|w_1-w_2\| \leq \left(\sup_{u \in E_z} \|DH_u\|\right) \|u_1-u_2\|\leq 2Kd(z,\mathscr C)^{-1}\|u_1-u_2\|
		\end{align*}
		and so 
		$$\|DH_{u_1} - DH_{u_2}\| \leq [2Kd(z,\mathscr C)^{-1}]^3\cdot L\|u_1-u_2\|=8K^3Ld(z,\mathscr C)^{-3}\|u_1-u_2\|.
		$$
		Using Remark \ref{multiplicative constant}, \hyperref[A7]{(A7)} is established.
	\end{proof}

	\begin{proposition}\label{prop:adaptedness}
		The following holds for $\delta>0$ small. If $G \in \mathcal{U}$ admits a
		MME $\mu$, then $\mu$ is an expanding adapted measure.
	\end{proposition}
	
	\begin{proof}
		We may assume that $\mu$ is ergodic.
		Since every $G\in\mathcal{U}$ is homotopic to $L$,
		\[
		\deg(G)=\deg(L)=\lambda_1\lambda_2=:d .
		\]
		The Misiurewicz--Przytycki inequality \cite{MisiurewiczPrzytycki1977} implies
		\[
		h_{\mu}(G)=h_{\mathrm{top}}(G)\ge \log\deg(G)=\log(\lambda_1\lambda_2).
		\]
		For $\delta>0$ small, we have $\|DG\|_{C^{0}}<\lambda_1\lambda_2$.
		
		Since $G$ is $C^{2}$ on the compact manifold $\mathbb{T}^{2}$, the function
		$\log^{+}\|DG\|$ is bounded, hence integrable. In particular, we can apply the
		Oseledets theorem: for $\mu$-a.e. $z\in\mathbb{T}^{2}$ the Lyapunov
		exponents $\chi_{1}\ge\chi_{2}$ exist. Note that
		\[
		\chi_{1},\chi_{2}\le \log\|DG\|_{C^{0}}<\log(\lambda_1\lambda_2).
		\]
		On the other hand, by the Margulis-Ruelle inequality for $C^{1}$ endomorphisms (see
		\cite[Theorem~II.1.1]{qian2009smooth}),
		\[
		\chi_{1}^{+}+\chi_{2}^{+}\;\ge\;h_{\mu}(G)\;\ge\;\log(\lambda_1\lambda_2)>0 .
		\]
		If $\chi_{2}\le 0$, then $\chi_{2}^{+}=0$ and the inequality above gives
		$\chi_{1}\ge\log(\lambda_1\lambda_2)$, contradicting $\chi_{1}<\log(\lambda_1\lambda_2)$.
		Hence $\chi_{2}>0$, and consequently $\chi_{1}\ge\chi_{2}>0$. Therefore $\mu$
		is an expanding measure.
		
		Now let us prove that $\mu$ is adapted.
		Applying the Kingman Subadditive Ergodic Theorem (see for instance \cite[Theorem 3.3]{oliveiraviana2014}) to the sequence
		$f_{n}(z):=\log|\det DG^{n}_{z}|$, the function
		
		\[
		f^{*}(z)\;:=\;\lim_{n\to\infty}\frac{1}{n}\log|\det DG^{n}_{z}|
		\]
		exists for $\mu$-a.e. $z$, and
		\[
		\int f^{*}\,d\mu
		\;=\;\inf_{n\ge 1}\frac{1}{n}\int f_{n}\,d\mu .
		\]
		By the Oseledets Theorem, $f^{*}=\chi_{1}+\chi_{2}$ $\mu$-a.e. Since
		$\chi_{1}+\chi_{2}>0$, it follows that
		\[
		\int f^{*}\,d\mu\;=\;\chi_{1}+\chi_{2}\;>\;0 .
		\]
		In particular, 
		$\int\log|\det DG_{z}|\,d\mu(z)
		\;=\;\int f_{1}\,d\mu
		\;>0 $. On the other hand, $\log|\det DG_{z}|\le 2\log^{+}\|DG\|_{C^{0}}$, which is
		bounded from above, so $\log|\det DG|\in L^{1}(\mu)$. Since $G\in C^2$, there exists $L>0$ such that
		$|\det DG_{z}|\le Ld(z,\mathscr{C}_{G})$ for all $z\in\mathbb{T}^{2}$,
		hence
		\[
		\log d(z,\mathscr{C}_{G})\;\ge\;\log|\det DG_{z}|-\log L .
		\]
		Thus, $\log d(\cdot,\mathscr{C}_{G})\in L^{1}(\mu) 
		$, which completes the proof.
	\end{proof}

	Recall that $\mathscr{C}_G$ is the critical set of $G$.

	\begin{lemma}\label{orbitaboacritico}
		The following holds for $\delta>0$ small. If $\mu$ is MME for $G$, then
		$\mu\left(\bigcup_{i\geq 0} G^i(\mathscr{C}_G)\right)=0$.
	\end{lemma}
	\begin{proof}
		
		By Proposition \ref{prop:adaptedness}, we have $\mu\left(\mathscr{C}_G\right)=0$.	
		Assume, by contradiction, that $\mu\left(G^i(\mathscr{C}_G)\right)= \tau > 0$ for some $i \ge 1$.
		Let $z\in \mathscr{C}_G$. Recalling that $E^c(z)=\ker(DG_z)$, if $v=v^c+v^u\in E^c(z)\oplus E^u(z)$
		then 
		$$
		DG_z(v)=DG_z(v^c)+DG_z(v^u)=DG_z(v^u),
		$$
		and so $G^n(\mathscr C_G)$ is a compact curve in the unstable cone $C^u$ for all $n\geq 1$. Since
		$G$ is $C^2$ close to $F$, we can take $C^u$ small enough so that 
		\begin{equation}\label{eq-expansion-u-cone}
			\lambda_2\|v\|\leq  \Vert{}DG_z v\Vert{} \leq (\lambda_2+\delta)\|v\|,\ \ \forall v\in C^u.
		\end{equation}
		Therefore, $G$ restricted to $A=G^i(\mathscr{C}_G)$  is a one-dimensional expanding map
		with expansion rate close to $\lambda_2$.
		Denote the length of a curve by $\ell(\,\cdot\,)$, and let $\ell_0=\ell(A)$. Fix $n\geq 1$.
		Since $G^n(A)$ is contained in $C^u$, 
		equation (\ref{eq-expansion-u-cone}) implies that $\ell(G^{n}(A)) \leq \ell_0(\lambda_2+\delta)^n$,
		and so $A$ can be covered by no more than $\tfrac{\ell_0(\lambda_2+\delta)^n}{\varepsilon}$ $(n,\varepsilon)$-Bowen balls.
		The Katok entropy formula then gives that 	
		$$
		h_{\mu}(G) = \lim_{\varepsilon\to 0}\limsup_{n\to\infty} \frac{1}{n} \log N_\mu(n,\varepsilon,\tau)\leq
		\lim_{\varepsilon\to 0}\limsup_{n\to\infty} \frac{1}{n} \log \left(\tfrac{\ell_0(\lambda_2+\delta)^n}{\varepsilon}\right)=
		\log(\lambda_2+\delta)<\log(\lambda_1\lambda_2),
		$$
		which is a contradiction for $0<\delta<\lambda_2(\lambda_1-1)$, 
	since $h_\mu(G)=h_{\rm top}(G)\geq\log(\lambda_1\lambda_2)$.
	Then $\mu\left(G^i(\mathscr{C}_G)\right) =  0$ for all $i \ge 0$, and the proof is complete.
	\end{proof}

	Finally, let us prove the \hyperref[maintheorem]{Main Theorem}.
	\begin{proof}[Proof of Main Theorem]
	
	Recall that $\mathcal U=\{G:d_{C^2}(F,G)<\delta\}$ for small $\delta>0$. If $G\in\mathcal U$ then:
	\begin{enumerate}[label=$\circ$,leftmargin=*]
		\item $G$ satisfies assumptions \hyperref[A5]{(A5)}--\hyperref[A7]{(A7)}, by Proposition \ref{a5a7robustness}.
		\item $G$ is topologically exact by Theorem \ref{revisitedtheoremb}, hence 
		condition (1) of Theorem \ref{yuriobtapol} holds. 
		\item Condition (2) of Theorem \ref{yuriobtapol} holds, by Lemma \ref{orbitaboacritico}.  
		\item Condition (3) of Theorem \ref{yuriobtapol} holds, by Proposition \ref{prop:adaptedness}.
	\end{enumerate}
	Applying Theorem \ref{yuriobtapol}, $G$ admits at most one MME. 
	Finally, since $G$ has a hyperbolic fixed point (see Section \ref{sec:example}), the last part of 
	Theorem \ref{yuriobtapol} implies that, if the MME exists, it is Bernoulli.
	\end{proof}

\section*{Acknowledgments}
This article is based on Elivan Neri's PhD thesis, defended in August 2026 \cite{Neri2026}. We
are grateful to for the hospitality of UFBA, UFC and USP, where the thesis was conducted.
Y. Lima and C. Lizana were partially supported by CNPq (Projeto Universal) projects 406750/2021-1, 404943/2023-3, and 401737/2025-0 (Brazil). Y. Lima was also supported by Instituto Serrapilheira grant
“Jangada Dinâmica: Impulsionando Sistemas Dinâmicos na Região Nordeste”, and FAPESP grant
2025/11400-7. 
E. Neri was supported by the Coordenação de Aperfeiçoamento de Pessoal de
Nível Superior - Brasil (CAPES) - Finance Code 001. 		

\section*{AI disclosure}

This article is based on the third author's PhD thesis. He defended in August 2026, prior to 
the release of strong LLN models. All proofs are human.
The third author used Gemini for redaction and to give a simpler
proof of Theorem \ref{revisitedtheoremb}.

	\bibliographystyle{amsalpha}
	\bibliography{LLN-references}
	
\end{document}